\documentclass[notitlepage,letterpaper, authoryear, 12pt]{elsarticle}
\usepackage[utf8]{inputenc}
\usepackage[T1]{fontenc}
\usepackage[margin=1in]{geometry}
\usepackage{amsmath,amssymb,amsthm}
\usepackage{booktabs}
\usepackage{xcolor}
\usepackage{tikz}
\usetikzlibrary{arrows.meta,positioning,shapes.geometric,calc}
\usepackage[round,authoryear]{natbib}
\usepackage[colorlinks=true,linkcolor=blue!50!black,citecolor=blue!50!black,urlcolor=blue!50!black]{hyperref}
\hypersetup{
  pdfauthor={Vincent Boyer, M. Ang\'elica Salazar-Aguilar}
}
\usepackage{setspace}
\newtheorem{proposition}{Proposition}
\newcommand{\UB}{\mathit{UB}}
\newcommand{\LB}{\mathit{LB}}
\begin{document}

\begin{frontmatter}

\title{Branch-and-price for the colored bin packing problem}

\author{Vincent Boyer}
\ead{vincent.boyer@tec.mx}
\address{Tecnol\'ogico de Monterrey, School of Engineering and Sciences, Monterrey, Nuevo Le\'on, Mexico}

\author{M. Ang\'elica Salazar--Aguilar\corref{cor1}}
\cortext[cor1]{Corresponding author}
\ead{maria.salazaragl@uanl.edu.mx}
\address{Universidad Aut\'onoma de Nuevo Le\'on, Facultad de Ingenier\'ia Mec\'anica y El\'ectrica, San Nicol\'as de los Garza, Nuevo Le\'on, M\'exico}

\begin{abstract}
In the colored bin packing problem, items have a size and a color, and the items of a bin must be arranged so
that no two adjacent items share a color; equivalently, no color may hold more than half of the items of a
bin, rounded up. We present a branch-and-price algorithm built on the matheuristic of da Silva, Borges and Schouery,
which provides the first solution, while column generation adds a safe lower bound and fractional solutions whose
roundings lead to better packings. The pricing problem, a colored knapsack problem with item multiplicities, is solved
by a labeling algorithm in which a single integer, the number of items still missing to separate the items of the
colors already processed, replaces the color counts. Labels with different numbers of items can thus be
compared, and identical items are handled together. Branching on the transition arcs of the dynamic program adds no
state to the pricing problem. On 1947 instances from the literature, three runs of 300 seconds prove the optimality of
1714 to 1727 instances, and all our runs together solve 1773, including 330 instances of da Silva, Borges and
Schouery not solved before, mostly closed by rounding the linear relaxation. On our pricing problems with
a capacity below $10^6$, the labeling algorithm is 2.7 and 5.2 times faster in geometric mean than the two dynamic
programs of Ciccarelli, Helber and M\"uhmer. On the largest instances, the master linear program, not the pricing
problem, limits the method.
\end{abstract}


\end{frontmatter}

\section{Introduction}\label{sec:intro}

The bin packing problem (BPP) seeks the minimum number of bins, each of capacity $L$, required to pack items of given sizes. It is among the most extensively studied problems in combinatorial optimization, and exact methods developed over the past thirty years have become highly effective \citep{delorme2016,wei2020,baldacci2024}. The \emph{colored bin packing problem} (CBPP) adds a color to each item and requires the contents of every bin to be ordered so that no two consecutive items share a color. A counting argument establishes that such an ordering exists if and only if no color accounts for more than $\lceil N/2\rceil$ of the $N$ items in the bin. Although this condition is easy to state and check, it alters the problem structure in a way that standard BPP methods cannot absorb directly.

The CBPP was introduced by \citet{dosa2014}, one year after \citet{balogh2013} had studied its two-color special case,
the black and white bin packing problem. Two applications are usually mentioned \citep{balogh2013,dasilva2024}. In the
layout of a web page or a social-media feed, informative items and advertisements of various heights are stacked
within the height of a screen, and two advertisements should not follow each other. In the planning of
commercial breaks on radio or television, spots of the same genre should not be broadcast one after the other; a break
is then a bin, and the genre of a spot is its color. Most of the early work on the problem concerns online and
approximation algorithms \citep{balogh2015online,balogh2015offline,bohm2018}; \citet{dasilva2024} review this literature.
Other packing problems with colored items should not be confused with the CBPP. In the problem of
\citet{kondakov2018}, items have no weight but a set of colors, and a bin may contain a limited number of distinct
colors; they solve it by branch-and-price with a variable neighborhood search in the pricing. In the bin packing problem with minimum
color fragmentation, studied recently by \citet{barkel2025}, the number of bins is fixed and the objective is to
spread each color over as few bins as possible. Neither problem has an order or adjacency condition.

Exact methods appeared only recently. \citet{borges2024} proposed five of them: a compact assignment model in the
spirit of the classical BPP model of \citet{martello1990}, two pseudo-polynomial arc-flow formulations extending that
of \citet{valerio1999}, and two set-partitioning formulations solved with the VRPSolver framework of
\citet{pessoa2020}. They also built a first benchmark of instances. \citet{dasilva2024} then proposed constructive
heuristics, a variable neighborhood search (VNS) and a matheuristic, which we call MH, that combines linear programming
with VNS and greedy randomized adaptive search; MH finds very good solutions within seconds. Together with these heuristics, they
assembled a benchmark of 1470 instances derived from classical BPP sets, and published the logs of all their runs,
including those of the models of \citet{borges2024}. Taken together, these results prove the optimality of 971
instances. We are not aware of any other exact method for the CBPP.

In column generation for the CBPP, the pricing problem asks for a feasible bin of maximum total dual value. This is
the \emph{colored knapsack problem} (CKP). \citet{ciccarelli2026} recently studied the CKP
on its own. They proposed two dynamic programs, DP1 and DP2, and a benchmark built from the pricing problems met in a
column generation for the CBPP and from synthetic instances. DP1, the faster of the two on average in their experiments,
processes the items one at a time, so identical copies of an item create many equivalent states, and, in practice, both
algorithms compare only states with the same number of items. \citet{ciccarelli2026approx} have since given the first approximation algorithm for
the CKP, with a tight worst-case ratio of 1/3, and two fully polynomial-time approximation schemes derived from DP1
and DP2.

In this paper we propose a branch-and-price algorithm for the CBPP. MH provides the initial solution and columns;
column generation then provides a lower bound that can prove optimality, and fractional solutions whose roundings lead
to better packings. The pricing problem is solved up to about 1400 times on one instance within 300 seconds, with dual
values that become nearly proportional to the sizes as column generation converges, so the efficiency of the pricing
algorithm is decisive. Our contributions are the following.
\begin{enumerate}
\item A labeling algorithm for the CKP with item multiplicities. The color condition of a partial bin is summarized by
a single integer, the \emph{deficit}: the number of items of colors not yet processed that the bin still needs for the
colors already processed to satisfy the condition. Together with the number of items, the deficit replaces the color
counts of earlier dynamic programs and yields a dominance rule between labels with different numbers of items that is
more general than theirs. Identical items are processed together, as one type with a multiplicity, and labels are compared on their load and
value after every type, not only at the end of a color.
\item A branching scheme on the transition arcs of the dynamic program. The dual value of a branching constraint is
added to a single transition, so the pricing problem keeps the same states at every node, and an integral arc flow
always decomposes into feasible bins.
\item A computational study on 1947 instances from the literature, each solved three times. The algorithm proves the
optimality of 330 instances of \citet{dasilva2024} for the first time, mostly by finding a better solution through
the rounding of the linear relaxation. We compare it with the compact models of \citet{borges2024} on the same machine
and its pricing algorithm with the published code of DP1 and DP2, and we identify the instances on which the master linear program, not the pricing
problem, is the bottleneck.
\end{enumerate}

The paper is organized as follows. Section~\ref{sec:model} states the problem and the set-partitioning formulation.
Section~\ref{sec:pricing} presents the labeling algorithm, Section~\ref{sec:branching} the branching scheme, and
Section~\ref{sec:algorithm} the complete algorithm. Section~\ref{sec:results} reports the computational experiments,
and Section~\ref{sec:conclusion} concludes.

\section{Problem and formulation}\label{sec:model}

\subsection{The problem}
Consider a set $I$ of item \emph{types} and an unlimited supply of bins, each of capacity $L$. Each type $i\in I$ has size $s_i\le L$, color $c_i\in\{1,\dots,Q\}$, and demand (multiplicity) $d_i\in\mathbb{Z}_+$, giving $n=\sum_{i\in I}d_i$ items in total. Partitioning $I$ by color yields the color classes $I_1,\dots,I_Q$. A bin configuration is represented by a multiplicity vector $a\in\mathbb{Z}_+^{I}$, with total load $S(a)=\sum_{i\in I}s_i a_i$, total item count $N(a)=\sum_{i\in I}a_i$, and color count $N_k(a)=\sum_{i\in I_k}a_i$ for each $k\in\{1,\dots,Q\}$. Vector $a$ defines a \emph{feasible bin} if
\begin{align}
& S(a)\le L, \qquad N(a)\ge 1, \qquad a_i\le d_i \quad (i\in I), \label{eq:knap}\\
& 2N_k(a)\le N(a)+1 \qquad (k=1,\dots,Q). \label{eq:color}
\end{align}
Inequality~\eqref{eq:color} is equivalent to requiring that no color exceeds $\lceil N(a)/2\rceil$ items, which is necessary and sufficient for the existence of a valid sequencing of the bin's contents with no two adjacent items of the same color: greedily appending an item of the most frequent remaining color distinct from the preceding one always succeeds under~\eqref{eq:color}, whereas if~\eqref{eq:color} fails, any permutation forces a monochromatic adjacent pair. The \emph{colored bin packing problem} (CBPP) asks for the minimum number of feasible bins needed to satisfy every demand $d_i$ exactly.

Two valid lower bounds follow immediately. The \emph{capacity bound} is $z_{\mathrm{cap}}=\lceil\sum_{i\in I}s_i d_i/L\rceil$. The \emph{color bound} arises from~\eqref{eq:color}: a bin containing $x$ items of color $k$ requires at least $x-1$ items of other colors, so any $z$-bin packing satisfies $n_k\le (n-n_k)+z$, equivalently, $z\ge z_{\mathrm{col},k}:=2n_k-n$, where $n_k=\sum_{i\in I_k}d_i$ is the total demand of color $k$. We denote by $\LB_0=\max\{z_{\mathrm{cap}},\,\max_{k=1,\dots,Q} z_{\mathrm{col},k}\}$ the resulting trivial lower bound.

\subsection{Set-partitioning formulation}

Let $\mathcal{P}$ be the set of feasible bins, and let $a_{ip}$ be the number of copies of type $i$ in bin
$p\in\mathcal{P}$. With an integer variable $\lambda_p$ for the number of times bin $p$ is used, the CBPP is
\begin{align}
\min\ & \textstyle\sum_{p\in\mathcal{P}}\lambda_p \label{eq:master}\\
\text{s.t.}\ & \textstyle\sum_{p\in\mathcal{P}} a_{ip}\lambda_p = d_i \qquad (i\in I), \label{eq:demand}\\
& \textstyle\sum_{p\in\mathcal{P}} \lambda_p \le \UB-1, \label{eq:zrow}\\
& \lambda_p\in\mathbb{Z}_+ \qquad (p\in\mathcal{P}). \nonumber
\end{align}
Constraint~\eqref{eq:zrow}, where $\UB$ is the value of the best known solution, asks for a strictly better solution;
it is part of the master at every node, the root included. When the linear relaxation becomes infeasible, the
incumbent is optimal. The demand constraints are equalities, as a bin holds at most $d_i$ copies of type $i$; with
equalities, the dual values are free in sign, which matters for the pricing problem below.

The linear relaxation of~\eqref{eq:master}--\eqref{eq:zrow} is solved by column generation
\citep{gilmore1961,lubbecke2005}. Let $\pi_i$ be the dual value of~\eqref{eq:demand} and $\rho\le 0$ that
of~\eqref{eq:zrow}. A bin $p$ has a negative reduced cost if $\sum_i\pi_ia_{ip}+\rho>1$, and the pricing problem is
\begin{equation}
v(\pi)=\max\Big\{\textstyle\sum_{i\in I}\pi_i a_i \;:\; a \text{ satisfies \eqref{eq:knap}--\eqref{eq:color}}\Big\},
\label{eq:pricing}
\end{equation}
a colored knapsack problem in which every item type has a bounded multiplicity and the profits may be negative.

\paragraph{Safe bounds} Column generation is stopped only when the exact pricing algorithm proves that no column has
a negative reduced cost. Even so, we never use the value of the restricted master as a bound. Let $\mu_r$ be the dual values of the branching rows $r$
of Section~\ref{sec:branching}, of right-hand sides $h_r$, and let $\rho$ and the $\mu_r$ be clipped to their sign
($\le 0$ for a row $\le$, $\ge 0$ for a row $\ge$). Let $\bar v$ be the largest value
$\sum_i\pi_ia_{ip}+\rho+\sum_r g_{rp}\mu_r$ of a bin $p\in\mathcal{P}$, where $g_{rp}\in\{0,1\}$ is the coefficient
of $p$ in row $r$: always 1 for a row on the number of bins, and 1 for a row on an arc if the path of $p$ uses the arc. If $\bar v>0$, the vector $(\pi,\rho,\mu)/\bar v$ is feasible for the dual of the linear relaxation
of the node, rows~\eqref{eq:zrow} and branching rows included: the clipping gives $\rho$ and $\mu$ their required
signs, and the division makes every reduced cost nonnegative. Hence
\begin{equation}
z_{LP}\;\ge\;\frac{\sum_i\pi_id_i+\rho(\UB-1)+\sum_r\mu_rh_r}{\bar v}
\label{eq:farley}
\end{equation}
\citep{farley1990}; the term $\rho(\UB-1)$ is not dropped, since $\rho$ also enters $\bar v$. Without
row~\eqref{eq:zrow} and branching rows, $\bar v=v(\pi)$ and~\eqref{eq:farley} is the classical bound
$\sum_i\pi_id_i/v(\pi)$. Every lower bound we report, and every pruning decision, uses~\eqref{eq:farley} with an exact value,
or an upper bound, of $\bar v$ returned by the labeling algorithm, and with the dual values actually used in the
pricing problem. It protects
the bounds against the tolerances of the linear programming solver.

\section{A labeling algorithm for the pricing problem}\label{sec:pricing}

\subsection{States}

The labeling algorithm builds a bin by deciding, for one type after the other, how many copies it takes. The types
are processed in a fixed \emph{canonical order}: colors by non-increasing total demand, and within a color, types by
non-increasing size. The types of a color are thus consecutive; we call them a \emph{block}. When the decisions for
the first $j$ types have been made, a partial bin is described by a label
\[
(t,\,b,\,e,\,q,\,f),
\]
where $t$ is the number of items in the bin, $b$ the number of items of the block being processed, $q$ the load, $f$
the total dual value, and $e$ the deficit defined below. The labeling algorithm starts from the empty label
$(0,0,0,0,0)$. A label is extended by choosing a number $m$ of copies of the
next type $i$, with $0\le m\le\min\{d_i,\lfloor(L-q)/s_i\rfloor\}$; then $t$ and $b$ increase by $m$, $q$ by $ms_i$ and
$f$ by $m\pi_i$. When the last type of a block has been processed, the block is \emph{closed}:
\begin{equation}
e\leftarrow\max\{0,\;e-b,\;2b-t-1\},\qquad b\leftarrow 0. \label{eq:deficit}
\end{equation}

The deficit has a simple meaning. Let $D$ be the largest number of items of one color among the closed blocks. By
induction on~\eqref{eq:deficit}, $e=\max\{0,\,2D-1-t\}$: it is the number of items that must still be added to the bin,
from blocks not yet closed, for the closed colors to satisfy~\eqref{eq:color}. Indeed, closing a block with $b$ items
when the bin holds $t$ items lowers the requirement $2D-1-(t-b)$ of the earlier colors by $b$ once the $b$ new items
are counted, to $e-b$ when $e>0$, and adds the requirement $2b-1-t$ of the new color. A complete label, after the last type,
describes a feasible bin if and only if $e=0$ and $t\ge 1$; its number of items $t$ is then $N(a)$, $a$ being
the bin it describes.

DP1 of \citet{ciccarelli2026} keeps the largest color count $D$ and the number of items $t$ as two separate parts of the
state, and resets $D$ to 0 at the end of a color when $2D\le t+1$, or earlier if the items left in the color cannot violate
the condition either, since the colors already processed can then no longer
violate the condition (their DOMINANCE~2). At the end of a color and for a given number of items, the deficit distinguishes the same cases: it is 0
when $D$ is reset, and determines $D$ otherwise. It is a more compact state, which also makes labels with different numbers of items
directly comparable.

\subsection{Dominance}

Two labels with the same values of $(t,b,e)$ are compared on their load and value: the lighter one dominates if its
value is at least as large. At the end of a block, where $b=0$ for every label, a stronger rule applies.

\begin{proposition}\label{prop:dominance}
After the closing of a block, a label $(t_1,0,e_1,q_1,f_1)$ dominates a label $(t_2,0,e_2,q_2,f_2)$ if
$t_1\ge t_2$, $e_1\le e_2$, $q_1\le q_2$ and $f_1\ge f_2$.
\end{proposition}

\begin{proof}
Take any completion, a choice of copies for the remaining types, that turns the second label into a feasible bin. The
same completion fits in the first label, since $q_1\le q_2$, and adds the same value. It remains to see that it leads
the first label to $e=0$. Both labels receive the same items, so the order $t_1\ge t_2$ is kept; and if $e_1\le e_2$
and $t_1\ge t_2$ before a block is closed with $b$ items, then $e_1-b\le e_2-b$ and $2b-t_1-1\le 2b-t_2-1$, so the
order $e_1\le e_2$ is kept by~\eqref{eq:deficit}. The final deficit of the first label is thus 0.
\end{proof}

Inside a block, labels are compared only when their $(t,b,e)$ are equal, because the deficit after the closing of the
block also depends on $b$: if $x$ more items of the block are added, \eqref{eq:deficit} gives
$\max\{0,\,e-b-x,\,2b-t-1+x\}$, and an item of the current color helps the earlier colors but counts against the
current one. The labels $(3,3,0)$ and $(2,1,0)$, written $(t,b,e)$, show it: the first holds more items with the same
deficit, but the closing of the block gives it a deficit of 2 and the second a deficit of 0. A comparison across values
of $b$ would require, besides $t_1\ge t_2$, the conditions $e_1-b_1\le e_2-b_2$ and $2b_1-t_1\le 2b_2-t_2$;
Proposition~\ref{prop:dominance} is the case $b_1=b_2=0$. We do not use this extension.

\citet{ciccarelli2026} state a dominance rule for states with different numbers of items but, for practical
reasons, apply it only to states with the same number. With the deficit, the comparison across numbers of items costs
no more than the restricted one: a label holding more items, which leaves more room for the colors to come, may
dominate one holding fewer. The rule is also more general than theirs in its unrestricted form, which requires
$t_1\ge t_2$ and $D_1\le D_2$, even with $D$ reset to 0 as above: these two conditions imply $e_1\le e_2$, but not
conversely. A label with $t=4$ items and $D=3$, for instance, may dominate a label with $t=2$ and $D=2$: both have a
deficit of 1, so that $D$ is reset in neither, and the first has the larger color count. We implement the test with a two-dimensional Fenwick tree over $(t,e)$, scanning the
labels by non-decreasing load.

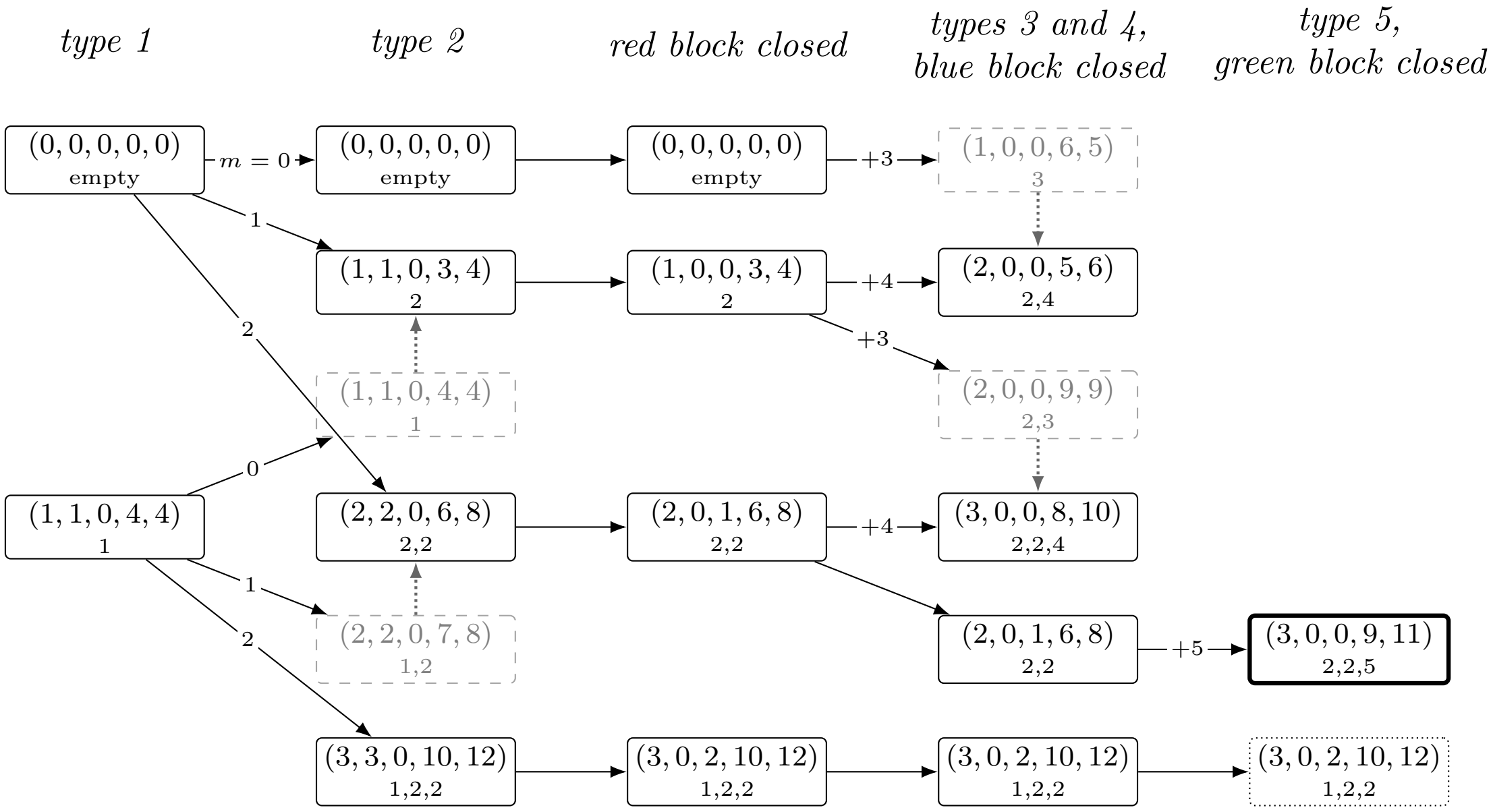
\begin{figure}[tbp]
\centering
\begin{tikzpicture}[
  x=3.05cm, y=-1.2cm,
  lab/.style={draw, rounded corners=1.5pt, inner sep=1.6pt, align=center, font=\scriptsize, minimum width=1.95cm},
  dom/.style={lab, draw=gray!70, dashed, text=gray},
  bad/.style={lab, draw=black, densely dotted},
  best/.style={lab, very thick},
  ext/.style={-{Latex[length=1.6mm]}, thin},
  lbl/.style={font=\tiny, inner sep=1pt, fill=white},
  domarrow/.style={-{Latex[length=1.6mm]}, densely dotted, gray!80!black, thick},
  hdr/.style={font=\footnotesize\itshape, align=center}
]
\newcommand{\lbx}[2]{$(#1)$\\[-1pt]{\tiny #2}}
\node[hdr] at (0,-0.95) {type 1};
\node[hdr] at (1,-0.95) {type 2};
\node[hdr] at (2,-0.95) {red block closed};
\node[hdr] at (3,-0.95) {types 3 and 4,\\ blue block closed};
\node[hdr] at (4,-0.95) {type 5,\\ green block closed};
\node[lab] (A1) at (0,0) {\lbx{0,0,0,0,0}{empty}};
\node[lab] (B1) at (0,3) {\lbx{1,1,0,4,4}{1}};
\node[lab] (A2) at (1,0) {\lbx{0,0,0,0,0}{empty}};
\node[lab] (C2) at (1,1) {\lbx{1,1,0,3,4}{2}};
\node[lab] (D2) at (1,3) {\lbx{2,2,0,6,8}{2,2}};
\node[dom] (B2) at (1,2) {\lbx{1,1,0,4,4}{1}};
\node[dom] (E2) at (1,4) {\lbx{2,2,0,7,8}{1,2}};
\node[lab] (F2) at (1,5) {\lbx{3,3,0,10,12}{1,2,2}};
\draw[ext] (A1) -- node[lbl,pos=.45]{$m=0$} (A2);
\draw[ext] (A1) -- node[lbl,pos=.45]{$1$} (C2);
\draw[ext] (A1) -- node[lbl,pos=.45]{$2$} (D2);
\draw[ext] (B1) -- node[lbl,pos=.45]{$0$} (B2);
\draw[ext] (B1) -- node[lbl,pos=.45]{$1$} (E2);
\draw[ext] (B1) -- node[lbl,pos=.45]{$2$} (F2);
\draw[domarrow] (B2) -- (C2);
\draw[domarrow] (E2) -- (D2);
\node[lab] (A3) at (2,0) {\lbx{0,0,0,0,0}{empty}};
\node[lab] (C3) at (2,1) {\lbx{1,0,0,3,4}{2}};
\node[lab] (D3) at (2,3) {\lbx{2,0,1,6,8}{2,2}};
\node[lab] (F3) at (2,5) {\lbx{3,0,2,10,12}{1,2,2}};
\draw[ext] (A2) -- (A3);
\draw[ext] (C2) -- (C3);
\draw[ext] (D2) -- (D3);
\draw[ext] (F2) -- (F3);
\node[dom] (G4) at (3,0) {\lbx{1,0,0,6,5}{3}};
\node[lab] (H4) at (3,1) {\lbx{2,0,0,5,6}{2,4}};
\node[dom] (I4) at (3,2) {\lbx{2,0,0,9,9}{2,3}};
\node[lab] (J4) at (3,3) {\lbx{3,0,0,8,10}{2,2,4}};
\node[lab] (D4) at (3,4) {\lbx{2,0,1,6,8}{2,2}};
\node[lab] (F4) at (3,5) {\lbx{3,0,2,10,12}{1,2,2}};
\draw[ext] (A3) -- node[lbl,pos=.45]{$+3$} (G4);
\draw[ext] (C3) -- node[lbl,pos=.45]{$+4$} (H4);
\draw[ext] (C3) -- node[lbl,pos=.45]{$+3$} (I4);
\draw[ext] (D3) -- node[lbl,pos=.45]{$+4$} (J4);
\draw[ext] (D3) -- (D4);
\draw[ext] (F3) -- (F4);
\draw[domarrow] (G4) -- (H4);
\draw[domarrow] (I4) -- (J4);
\node[best] (K5) at (4,4) {\lbx{3,0,0,9,11}{2,2,5}};
\node[bad] (F5) at (4,5) {\lbx{3,0,2,10,12}{1,2,2}};
\draw[ext] (D4) -- node[lbl,pos=.45]{$+5$} (K5);
\draw[ext] (F4) -- (F5);
\end{tikzpicture}
\caption{Labels $(t,b,e,q,f)$ of the example, with the types they contain below them. Solid arrows are extensions,
labeled by the number $m$ of copies or the type added. Dashed gray labels are dominated, and a dotted arrow points to
the label that dominates each of them. In the last two columns, only the labels discussed in the text are shown. The
thick label is the best feasible bin; the dotted one is infeasible ($e=2$).}
\label{fig:example}
\end{figure}

\paragraph{Example} Let $L=10$ and consider five types, numbered in the canonical order: types 1 and 2 are red, of
sizes 4 and 3 and demands 1 and 2; types 3 and 4 are blue, of sizes 6 and 2 and demand 1; type 5 is green, of size 3
and demand 1. The dual values are $\pi_1=\pi_2=4$, $\pi_3=5$, $\pi_4=2$ and $\pi_5=3$. Figure~\ref{fig:example} shows
the labels, leaving aside the bounds and tests of the next subsection.

Type 1 extends the empty label into $(0,0,0,0,0)$ and $(1,1,0,4,4)$, and type 2, with up to two copies, extends these
into six labels; in $(3,3,0,10,12)$, $b=3$ counts the items of both red types. Two of the six labels are dominated by
a label with the same $(t,b,e)$, lighter and of the same value: $(1,1,0,4,4)$ by $(1,1,0,3,4)$, and $(2,2,0,7,8)$ by
$(2,2,0,6,8)$. When the red block is closed, \eqref{eq:deficit} sets the deficit of the label with two red items to 1,
as it needs one more item of another color, and that of the label with three red items to 2, which the capacity left
cannot satisfy.

When the blue block is closed, Proposition~\ref{prop:dominance} compares labels with different numbers of items:
$(1,0,0,6,5)$ is dominated by $(2,0,0,5,6)$, which holds more items, is lighter and has a larger value. Likewise,
$(2,0,0,9,9)$ is dominated by $(3,0,0,8,10)$, although the largest color count of the latter, 2, exceeds that of the
former, 1: a rule restricted to labels with the same number of items does not detect these dominances. In $(3,0,0,8,10)$, the item of type 4 has brought the
deficit back to 0. After the green block, the best label with $e=0$ is $(3,0,0,9,11)$, two red items and a green one,
which can be arranged as red, green, red. The label $(3,0,2,10,12)$ has a larger value, but its three red items make
it infeasible.

\subsection{Bounds and fathoming}

A label is discarded when its value plus an upper bound on the value of any completion cannot exceed the current
threshold $\theta$; at the root, $\theta$ is the value above which a column has a negative reduced cost, raised to the
$K$-th best value found so far when $K$ columns are already in hand. The completion bound is the optimal value of the
bounded knapsack problem over the remaining types, colors ignored, read in a table computed once per call by dynamic
programming. When the table would have more than $3\cdot 10^7$ entries, which happens when the capacity is large, we
use instead the smallest of three cheap bounds, none of which dominates the others: the capacity times the best
value-to-size ratio, the sum of the largest values of as many items as can still fit, and the Dantzig bound of a
superset of the remaining types, computed at a few checkpoints of the canonical order. The superset may contain types
with a better ratio, so the last bound does not imply the first.

Two counting tests remove labels that cannot become feasible. The open color needs $2b-t-1$ further items from the
later blocks, and the closed colors need $e-b$ further items from the current and later blocks; in both cases we
compare with the largest number of items that still fit in the residual capacity, obtained by taking the smallest
items first.

Finally, we use the fathoming rule of \citet{ciccarelli2026}, their FATHOMING~3: when the knapsack completion read in the
table, together with the label, forms a feasible bin, it is the best completion of the label; the bin is recorded and
the label is not extended. Applied to the empty label, this rule solves the whole problem when the optimal knapsack
already satisfies the color condition, which is frequent in the first iterations of column generation.

\subsection{Use in column generation}

Each call returns two results to column generation. The first is a set of up to $K=20$ columns, the best ones the
algorithm meets. The second is an upper bound on $\bar v$ for~\eqref{eq:farley}: the largest of the best value found,
the values recorded by fathoming, and the largest bound of a pruned label. This bound is valid in all cases, and it is
the exact maximum when the threshold has not been raised above the reduced cost criterion and at least one column is
returned.

The exact algorithm is called only when two cheaper procedures fail to find a new column: a greedy heuristic, which
fills a bin by non-increasing ratio of dual value to size from each of the 300 types of largest dual value, and a beam
version of the labeling algorithm that keeps the 100 most promising labels of each stage. Since the exact algorithm is
needed anyway to prove that column generation has converged and to compute~\eqref{eq:farley}, the heuristics only
save time in the intermediate iterations.

\subsection{Relation to DP1}

The labeling algorithm can be seen as an extension of DP1 of \citet{ciccarelli2026} to item types with
multiplicities, with the deficit in place of the color counts and the dominance rule of
Proposition~\ref{prop:dominance}. The worst-case complexity does not improve: for a fixed number of items $t$, the
deficit is determined by the largest color count and takes no more values than it, and both algorithms run
in $O(Ln^4)$ time in the worst case. The gain is practical. Processing the $d_i$ copies of a type in one stage removes
the equivalent labels that DP1 creates when it chooses which copies to take, and the comparison of loads and values after
every type, not only at the end of a color, limits the number of labels, which is essential when the capacity is too large
for a knapsack table. Section~\ref{sec:dpcmp} reports the resulting speed-ups.

\paragraph{Implementation} Some choices that do not change the result of the algorithm are meant to reduce its time and
memory. The labels of a stage are stored in a plain array, and sorting brings together those with the same key, so no hash
table is needed. The bounds and the counting tests are applied before a label is stored, so that only the labels that pass
them are sorted and compared. Only the current stage keeps complete labels; for the earlier ones, we keep the parent of
each label and the number of copies taken, 8 bytes in all, which is enough to rebuild the columns. The sorted sizes used by
the counting tests are prepared only when the algorithm reaches a color, by filtering those of an earlier color, and are
kept for two colors at a time, and only the modified entries of the Fenwick trees are reset. Within the branch-and-price,
the knapsack table, the arrays of labels and the trees also keep their memory from one call to the next.

\section{Branching}\label{sec:branching}

The classical branching rule of \citet{ryan1981} on pairs of items does not suit our pricing algorithm: each branching
decision would have to be remembered in the labels, whose number then grows with the depth of the tree. We branch instead on quantities that the
labeling algorithm already computes.

\paragraph{Number of bins} The objective function is the total number of bins used. If the $z_{LP}$ value is fractional, the child $\sum_p\lambda_p\le\lfloor z_{LP}\rfloor$ is infeasible, and the only child that may contain a solution is the one with $\sum_p\lambda_p\ge\lceil z_{LP}\rceil$. The dual value of this constraint only shifts the reduced costs of all columns by the same amount.

\paragraph{Transition arcs} Since the canonical order is fixed for the whole tree, every bin corresponds to exactly one
path of labels: for each type of the order, the label before the type and the number $m$ of copies taken, $m=0$
included. We call the pair (label key $(t,b,e,q)$ before type $i$, number $m$) a \emph{transition arc}. The flow of an
arc in a solution $\lambda$ of the master is the sum of the $\lambda_p$ over the bins whose path uses it; it may exceed 1,
as many bins share the first arcs of their paths. When the
number of bins is integral but $\lambda$ is not, we look for an arc with a fractional flow $\phi$ and create two
children with the constraints
\[
\textstyle\sum_{p\ni \text{arc}}\lambda_p\le\lfloor\phi\rfloor
\qquad\text{and}\qquad
\textstyle\sum_{p\ni \text{arc}}\lambda_p\ge\lceil\phi\rceil .
\]
We choose the arc of the earliest type in the canonical order among those whose fractional part lies between 0.1 and
0.9, or among all fractional arcs if there is none, and break ties by the fractional part closest to $1/2$.

The dual value of such a constraint is added to the value of a label when it uses the arc, at the corresponding stage
of the labeling algorithm, and no state is added: labels with the same key still merge exactly. Labels with different
keys, however, may meet different branched arcs later, so the dominance tests of Section~\ref{sec:pricing} require a margin equal to
the sum of the absolute dual values of the branched arcs ahead, and the fathoming rule is applied only when no branched
arc lies ahead.

If every arc flow is integral, $\lambda$ may still be fractional, but the arc flows can be decomposed into feasible bins
by following, from the empty label, arcs with a positive remaining flow: every path of the label graph that ends in a
label with $e=0$ is a feasible bin. The node is then solved. The branching scheme is therefore complete, and the depth
of the tree is bounded.

Nodes are explored best first, by the bound of their parent, with ties broken in favor of the deepest and then the
most recently created node. A node whose first linear program has the value of the parent bound skips column
generation, since its bound cannot be lower than its parent's.

\section{The complete algorithm}\label{sec:algorithm}

\subsection{Primal side}

Since most instances are closed by finding a solution of value $\LB_0$, the primal side matters as much as the bound.
Before the root, we build a first solution with a constructive heuristic, the \emph{pressure heuristic}: bins are filled one at
a time, larger items first, the color with the highest pressure $2r_k-r$ first ($r_k$ and $r$ being the numbers of
items of color $k$ and of all colors still to pack), keeping room for the smallest item of that color. We then run
the matheuristic MH of \citet{dasilva2024} for 60 seconds, with the code of its authors, which stops earlier if it
reaches $\LB_0$. The bins of the
best solution, of the pressure heuristic and of the pool of bins kept by MH (those with a load of at least
$\sum_is_id_i-(\UB-2)L$) are the first columns of the master.

A single rounding procedure turns a solution $\lambda$ of a linear program into a packing: the columns are taken by
non-increasing $\lambda_p$, with $\lceil\lambda_p\rceil$ copies of each as long as they fit in the remaining demand, and
the remaining items are packed by the repair procedure of MH followed by a variable neighborhood descent
\citep{mladenovic1997}. It is applied once at every node of the tree, from the solution of the node; it takes about a
millisecond and about 0.1\% of the time of the tree.

After the root linear program, a relax-and-fix heuristic runs for at most 60 seconds, in the spirit of the diving
heuristics of \citet{sadykov2019}, but without pricing. It uses the columns of the root master whose reduced cost is at
most $\UB-1-z_{LP}$: with $\bar c_p\ge 0$ the reduced costs at the converged root, every solution of the master
with at most $\UB-1$ bins satisfies $\sum_p\bar c_p\lambda_p\le\UB-1-z_{LP}$, since $\rho\le 0$, so it can only use
these columns. A node of the
heuristic is a set $F$ of fixed bins. Its linear program, solved by the barrier method without crossover, covers the
demand left by $F$ with at most $\UB-1-|F|$ bins, and the node is abandoned if $|F|$ plus the rounded-up value of this
program reaches $\UB$. Otherwise, if some column has $\lambda_p\ge 1$, all such columns are fixed, $\lfloor\lambda_p\rfloor$
copies of each; if not, the column with the largest value is fixed, or the second largest at the cost of one
discrepancy. The heuristic repeats this dive with at most $0,1,2,\dots$ discrepancies, as in a limited discrepancy
search. A dive that covers the whole demand gives a packing, and the rounding procedure is applied to the first linear
program and to every node below which the dive is abandoned. The heuristic stops after 60 seconds or when
$\UB=\LB$.

\subsection{Solving the master}

The master is solved by the primal simplex method, warm started across the whole tree. Artificial variables with a
large cost make every node feasible at first; they are fixed to zero as soon as the linear program is feasible without
them, so that their cost no longer distorts the dual values, and freed again if a later linear program is
infeasible or fails numerically. Columns that have not been useful for a number of
iterations leave the master and are kept in a pool, which is priced first.

A new column is accepted only if its reduced cost is below $-\max\{10^{-6},-\gamma\}$, where $\gamma$
is the most negative reduced cost, computed with our own dual values, of the columns already in the master; the same
threshold is used to prune labels. Part of the validation of the pricing algorithm was to check that the columns
already in the master are not generated again.

\subsection{Outline of the algorithm}

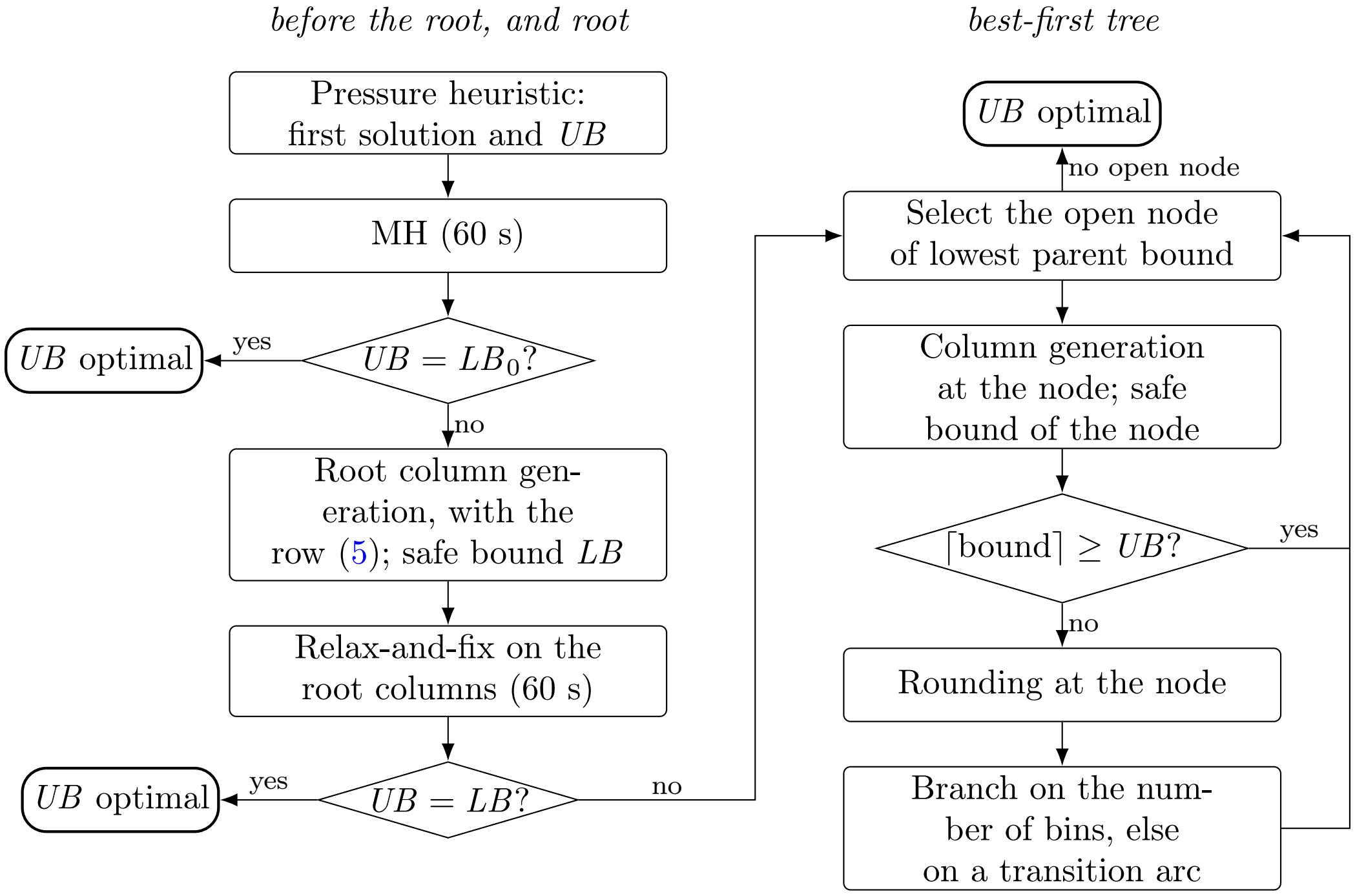
\begin{figure}[tbp]
\centering
\begin{tikzpicture}[
  node distance=4.5mm and 10mm,
  box/.style={draw, rounded corners=2pt, align=center, font=\footnotesize, text width=4.3cm, minimum height=7.5mm,
    inner sep=2.5pt},
  dec/.style={draw, diamond, aspect=3.4, align=center, font=\footnotesize, inner sep=0.5pt},
  term/.style={draw, rounded corners=7pt, thick, align=center, font=\footnotesize, minimum height=6.5mm,
    inner sep=2.5pt},
  arr/.style={-{Latex[length=1.8mm]}},
  lab/.style={font=\scriptsize, inner sep=1.5pt},
  hdr/.style={font=\footnotesize\itshape, align=center}
]
\node[box] (rc) {Pressure heuristic: first solution and $\UB$};
\node[box, below=of rc] (mh) {MH (60 s)};
\node[dec, below=of mh] (d1) {$\UB=\LB_0$?};
\node[box, below=of d1] (cg) {Root column generation, with the row~\eqref{eq:zrow}; safe bound $\LB$};
\node[box, below=of cg] (rd) {Relax-and-fix on the root columns (60 s)};
\node[dec, below=of rd] (d2) {$\UB=\LB$?};
\node[term, left=of d1] (t1) {$\UB$ optimal};
\node[term, left=of d2] (t2) {$\UB$ optimal};
\node[box, right=18mm of mh] (sel) {Select the open node of lowest parent bound};
\node[term, above=of sel] (t3) {$\UB$ optimal};
\node[box, below=of sel] (ncg) {Column generation at the node; safe bound of the node};
\node[dec, below=of ncg] (d3) {$\lceil\text{bound}\rceil\ge\UB$?};
\node[box, below=of d3] (nr) {Rounding at the node};
\node[box, below=of nr] (br) {Branch on the number of bins, else on a transition arc};
\node[hdr] at (rc |- t3.north) [above=3mm] {before the root, and root};
\node[hdr] at (sel |- t3.north) [above=3mm] {best-first tree};
\draw[arr] (rc) -- (mh);
\draw[arr] (mh) -- (d1);
\draw[arr] (d1) -- node[lab, right]{no} (cg);
\draw[arr] (d1) -- node[lab, above]{yes} (t1);
\draw[arr] (cg) -- (rd);
\draw[arr] (rd) -- (d2);
\draw[arr] (d2) -- node[lab, above]{yes} (t2);
\coordinate (gx) at ($(mh.east)!0.5!(sel.west)$);
\draw[arr] (d2.east) -- node[lab, above, pos=.5]{no} (gx |- d2) -- (gx |- sel) -- (sel.west);
\draw[arr] (sel) -- node[lab, right]{no open node} (t3);
\draw[arr] (sel) -- (ncg);
\draw[arr] (ncg) -- (d3);
\draw[arr] (d3) -- node[lab, right]{no} (nr);
\draw[arr] (nr) -- (br);
\coordinate (rx) at ([xshift=7mm]br.east);
\draw (d3.east) -- node[lab, above]{yes} (rx |- d3);
\draw[arr] (br.east) -- (rx |- br) -- (rx |- sel) -- (sel.east);
\end{tikzpicture}
\caption{Flow of the algorithm. The time limit, which includes MH, may stop it at any point; the reported lower
bound is then the smallest bound of the open nodes. An infeasible root linear program gives $\LB=\UB$.}
\label{fig:flow}
\end{figure}

Figure~\ref{fig:flow} shows the complete algorithm. All its steps run within one time limit, which includes MH. The
root bound is the safe bound~\eqref{eq:farley} of the master with the row~\eqref{eq:zrow}, and the tree is explored
best first until its bound meets the incumbent or the time runs out.

\paragraph{Lost nodes} A node whose pricing problem exceeds the memory limits of the labeling algorithm
($10^7$ labels in one stage or $2\cdot 10^8$ stored labels), or whose linear program does not end with an optimal status, is
recorded as lost, and its bound then caps the reported lower bound. This never happened in the runs of 300 seconds. In
the runs of one hour, it happened on ten instances, always because a pricing problem exceeded the label limits:
in the tree of six AI instances with 20 colors (Section~\ref{sec:explosion}), and at the root of four random instances
with 10\,002 items (Section~\ref{sec:lp}). The linear programming solver never failed. No reported bound
changed: the lost nodes of the tree had the root bound, and when the root itself is lost, the run stops and
reports $\LB_0$, the bound it had before column generation.

\section{Computational results}\label{sec:results}

\subsection{Setting}

The algorithm is written in C++ and uses Gurobi 13.0.1 \citep{gurobi13} for the linear programs. Unless stated otherwise, all runs were made on
a laptop with an Intel Core i7-11850H processor at 2.5~GHz and 64~GB of memory, under Windows~11, with frequency boost
disabled so that runs in parallel do not influence each other's clock speed. Every run uses one thread, and eight runs
are executed at the same time, also for the runs of one hour. The time limit, 300 seconds unless stated otherwise, includes the 60 seconds of MH. It covers all the phases together:
MH and the relax-and-fix of the root receive at most the time left, as does every linear program; only a
pricing call or a rounding in progress is not interrupted. The primal heuristics may thus take 120 of the 300 seconds, but MH stops
as soon as it reaches $\LB_0$, and the relax-and-fix runs only on the instances not closed by the root
linear program. On the instances where the tree is explored, both phases use their 60 seconds, which reduces the
time left for the tree; Section~\ref{sec:open} gives the open instances one hour. The feasibility of every solution is checked systematically.

\paragraph{Instances} We use the 1470 instances of \citet{dasilva2024}: the AI instances of the BPPLIB
\citep{delorme2018} with about 201, 402 and 600 items, the triplet instances of Falkenauer with 60 to 501 items, and two
families of random instances, \emph{Random10--80} (sizes uniform between 10\% and 80\% of the capacity) and
\emph{Random25--50} (triplets that fill a bin exactly, each colored so that it is a feasible bin, so that the
optimum is $n/3$), with 102 to 10\,002 items and a
capacity of 1001 or 1\,000\,001 (written $10^3$ and $10^6$ in the tables). Each set comes in up to five colorings: two, five or twenty colors drawn uniformly,
all items of different colors, and a two-color scheme (HalfQ2) in which, in every bin of an optimal
solution of the uncolored problem, the heavier half of the items, rounded up, receive one color and the others the second color. We add the three families of \citet{borges2024}, which we regenerated
from their description as the original files are not public: 360 uniform instances (U), 60 instances whose colors
follow a Zipf distribution (Z), and 57 instances obtained by coloring the ANI instances of the BPPLIB. The benchmark has
1947 instances in total.

\paragraph{Repeated runs} MH and the relax-and-fix of the root are limited in time, not in iterations, so two
runs of the same code on the same instance do not start the tree from the same columns, and the trees then diverge.
We therefore solved every instance three times and report the best, average and worst number of optimal solutions.

\subsection{Main results}\label{sec:main}

Table~\ref{tab:main} summarizes the results by family and size; for the random sets, the size is given by the number
of items and the capacity. Column \emph{Inst.} is the number of instances, and column \emph{Pub.} the number whose optimality
was proved in the results published by \citet{dasilva2024}. The three columns \emph{Opt.} give the number of instances
solved to optimality within 300 seconds in the best, average and worst of our three runs, and \emph{Time} the average
running time per instance in seconds, all instances included. The last four columns combine all our runs, keeping for
each instance the best lower bound and the best solution found: \emph{All} is the number of instances solved,
\emph{New} the number of these that had not been solved before, \emph{Better} the number of instances whose best known
solution is improved, and \emph{Gap} the average gap of the instances that remain unsolved, in percent of the lower
bound. A dash in column \emph{Gap} means that all instances of the group are solved; in columns \emph{Pub.},
\emph{New} and \emph{Better}, it means that no published result exists, as we regenerated the instances of
\citet{borges2024}.

Over the three runs, 1727, 1722 and 1714 instances are solved to optimality within 300 seconds, with an average running
time of 58 seconds per instance. Counting every run, including the one-hour runs of Section~\ref{sec:open}, and
combining the best bound and the best solution found for each instance, 1773 instances are solved. In
Table~\ref{tab:main}, the best and worst runs are taken group by group, and in the last row for the whole benchmark, so the
columns need not add up.

\begin{table}[htbp]
\centering\footnotesize
\setlength{\tabcolsep}{5.8pt}
\caption{Results by family and size.}
\label{tab:main}
\begin{tabular}{llrrrrrrrrrr}
\toprule
Family & Size & Inst. & Pub. & \multicolumn{3}{c}{Opt.} & Time & All & New & Better & Gap \\
\cmidrule(lr){5-7}
 & & & & best & avg. & worst & & & & & \\
\midrule
AI & 201 & 250 & 222 & 250 & 248.7 & 248 & 26.2 & 250 & 28 & 28 & -- \\
 & 402 & 250 & 129 & 220 & 217.0 & 213 & 81.5 & 235 & 107 & 107 & 0.76 \\
 & 600 & 250 & 19 & 151 & 149.0 & 147 & 170.4 & 177 & 160 & 160 & 0.51 \\
FalkenauerT & 60 & 100 & 100 & 100 & 100.0 & 100 & 0.0 & 100 & 0 & 0 & -- \\
 & 120 & 100 & 100 & 100 & 100.0 & 100 & 0.3 & 100 & 0 & 0 & -- \\
 & 249 & 100 & 100 & 100 & 100.0 & 100 & 0.1 & 100 & 0 & 0 & -- \\
 & 501 & 100 & 100 & 100 & 100.0 & 100 & 0.3 & 100 & 0 & 0 & -- \\
Random10--80 & 102/$10^3$ & 15 & 13 & 15 & 15.0 & 15 & 36.1 & 15 & 2 & 0 & -- \\
 & 102/$10^6$ & 15 & 11 & 15 & 15.0 & 15 & 40.0 & 15 & 4 & 0 & -- \\
 & 501/$10^3$ & 15 & 14 & 15 & 15.0 & 15 & 31.9 & 15 & 1 & 0 & -- \\
 & 501/$10^6$ & 15 & 3 & 15 & 15.0 & 15 & 53.5 & 15 & 12 & 0 & -- \\
 & 2001/$10^3$ & 15 & 11 & 15 & 15.0 & 15 & 22.1 & 15 & 4 & 1 & -- \\
 & 2001/$10^6$ & 15 & 9 & 13 & 13.0 & 13 & 88.5 & 14 & 5 & 0 & 0.11 \\
 & 10002/$10^3$ & 15 & 11 & 12 & 11.3 & 11 & 95.5 & 12 & 1 & 1 & 0.02 \\
 & 10002/$10^6$ & 15 & 0 & 0 & 0.0 & 0 & 300.2 & 0 & 0 & 0 & 0.04 \\
Random25--50 & 102/$10^3$ & 25 & 25 & 25 & 25.0 & 25 & 0.3 & 25 & 0 & 0 & -- \\
 & 102/$10^6$ & 25 & 25 & 25 & 25.0 & 25 & 0.0 & 25 & 0 & 0 & -- \\
 & 501/$10^3$ & 25 & 25 & 25 & 25.0 & 25 & 0.4 & 25 & 0 & 0 & -- \\
 & 501/$10^6$ & 25 & 25 & 25 & 25.0 & 25 & 0.7 & 25 & 0 & 0 & -- \\
 & 2001/$10^3$ & 25 & 25 & 25 & 25.0 & 25 & 20.7 & 25 & 0 & 0 & -- \\
 & 2001/$10^6$ & 25 & 0 & 0 & 0.0 & 0 & 300.3 & 0 & 0 & 0 & 0.15 \\
 & 10002/$10^3$ & 25 & 4 & 6 & 6.0 & 6 & 267.5 & 9 & 6 & 6 & 0.03 \\
 & 10002/$10^6$ & 25 & 0 & 0 & 0.0 & 0 & 300.0 & 0 & 0 & 3 & 0.04 \\
U & 300 & 180 & -- & 180 & 180.0 & 180 & 19.7 & 180 & -- & -- & -- \\
 & 500 & 180 & -- & 179 & 179.0 & 179 & 19.1 & 179 & -- & -- & 0.44 \\
Z & 300 & 30 & -- & 30 & 30.0 & 30 & 0.0 & 30 & -- & -- & -- \\
 & 500 & 30 & -- & 30 & 30.0 & 30 & 0.0 & 30 & -- & -- & -- \\
ANI & 201 & 50 & -- & 50 & 50.0 & 50 & 61.8 & 50 & -- & -- & -- \\
 & 402 & 7 & -- & 7 & 7.0 & 7 & 61.6 & 7 & -- & -- & -- \\
\midrule
Total &  & 1947 & 971 & 1727 & 1721.0 & 1714 & 57.7 & 1773 & 330 & 306 &  \\
\bottomrule
\end{tabular}
\end{table}

The Falkenauer instances, the small and medium random instances and the families of \citet{borges2024} are all solved,
most of them in a few seconds; many are closed before the root, when the pressure heuristic or MH finds a solution of value $\LB_0$. The
difficulty lies elsewhere. On the AI instances, the root bound equals $\LB_0$, the optimal value of the uncolored
problem is $\LB_0$ by construction, and the question is whether the colors allow a solution of that value; our
algorithm solves 151 of the 250 instances with about 600 items in the best run, against 19 proved before. On most
of the largest random instances, with a capacity of $10^6$ and 2001 or 10\,002 items, the root linear program is not
solved within the time limit; we return to them in Section~\ref{sec:lp}.

The origin of the optimal solutions tells the same story. In the first run, the incumbent that closes an instance was
found by MH for 1155 instances, by the pressure heuristic for 288, by a rounding in the relax-and-fix for 124,
by a complete dive of the relax-and-fix for 97 and by the rounding at a tree node for 63. The tree rarely finds the closing solution; its role is
mostly to prove optimality. What it cannot close is hard on the primal side: of the 220 instances left open by the
first run, the 150 whose root linear program is solved all have a root bound equal to $\LB_0$, and 198 have a
gap of one bin.

\subsection{Comparison with the literature}\label{sec:literature}

\paragraph{Against the published results} On the 1470 instances of \citet{dasilva2024}, the published results, which
gather the solutions of their heuristics and the bounds of the exact models of \citet{borges2024}, prove the optimality
of 971 instances. We prove 1297, among which 330 had not been solved before; four instances solved before are not
solved by our runs. On 302 of the 330, the published bound was already tight and the gap is closed by a better
solution: 252 of these solutions come from the roundings of the linear relaxation, in the relax-and-fix of the
root or in the tree, and 50 from MH. On the other 28, our lower bound is better than the published one. These closures are robust: 257 of the 330
instances are solved by all three runs of 300 seconds, 60 by one or two of them, and 13 only within an hour.

Overall, our best solution is better than the best published one on 306 instances and worse, by one bin, on 6; our
lower bound is better on 28 instances and never worse. The improvements concentrate on the AI instances with 402 and
600 items, with 267 of the 306.

\paragraph{Against each published model} Our bound is better than that of each of the three compact models of
\citet{borges2024} on 66 to 309 instances. It is never worse, except on ten Random25--50 instances with 102 items and a capacity of
$10^6$, where the published log of the assignment model reports a lower bound of 35, whereas the optimal value is 34
by construction and our solutions with 34 bins are checked feasible. With capacity coefficients up to $10^6$ and
bins that are exactly full in an optimal solution, this is probably an effect of numerical tolerances. The logs of the two
set-partitioning models give a bound on 426 instances only; on all of them it equals ours, as expected from the same
relaxation. Together, these two models solve 317 of the 426 instances, and we solve all of them.

\paragraph{Compact models rerun on our machine} The published bounds were obtained with a time limit of 60 seconds per model, and of
1800 seconds for one of the two set-partitioning models. \citet{dasilva2024} report results obtained on an Intel Xeon
E5-2630 v4 processor at 2.2~GHz, whose single-thread speed is close to that of our processor with frequency boost
disabled. As the code of the models is not publicly available, we reimplemented the three compact models, the
assignment model and the two arc-flow models (CA-AF and AF-ml), and solved them with Gurobi on our machine, with one
thread, the limit of 300 seconds and MH as the initial solution, its time included, on a sample of 181 instances: four per family and
size for AI and ANI, one for the Falkenauer and random instances, and 10\% of U and Z, evenly spaced in each group. The
13 groups of random instances in which no root linear program is solved within 300 seconds are left out; our method
solves none of their instances. A run on all instances would take about a week, as the memory needed by the models
allows only three of them at a time. Models above a size threshold (20 million nonzeros for the assignment model, 5 and 3 million
arcs for the arc-flow models) were not built, as building them alone needs tens of gigabytes of memory.

Table~\ref{tab:borges} gives, for each model, the number of instances solved to optimality (\emph{opt.}) and the
number on which the model was too large to be built (\emph{n.b.}), and, for our algorithm, the number solved in the
best, average and worst of our three runs. Our algorithm solves 172 to 173 instances, the assignment model 113, and
the arc-flow models 97 and 64. The arc-flow models are strong on the Falkenauer and uniform instances, where they are
small, but their size grows with the capacity and the number of colors; on the AI instances, the assignment model is
the best of the three. We could not rerun the two set-partitioning models, which are built on the VRPSolver framework:
without the authors' code, a faithful reimplementation was out of reach.

\begin{table}[htbp]
\centering\footnotesize
\caption{Comparison with the compact models of \citet{borges2024}.}
\label{tab:borges}
\begin{tabular}{lrrrrrrrrrr}
\toprule
Set & Inst. & \multicolumn{2}{c}{Assignment} & \multicolumn{2}{c}{CA-AF} & \multicolumn{2}{c}{AF-ml} &
\multicolumn{3}{c}{This paper} \\
\cmidrule(lr){3-4}\cmidrule(lr){5-6}\cmidrule(lr){7-8}\cmidrule(lr){9-11}
& & opt. & n.b. & opt. & n.b. & opt. & n.b. & best & avg. & worst \\
\midrule
AI & 60 & 28 & 8 & 7 & 16 & 2 & 40 & 57 & 56.3 & 56 \\
FalkenauerT & 20 & 19 & 1 & 20 & 0 & 17 & 2 & 20 & 20.0 & 20 \\
Random & 51 & 32 & 11 & 32 & 11 & 26 & 19 & 46 & 46.0 & 46 \\
U & 36 & 28 & 0 & 31 & 0 & 19 & 3 & 36 & 36.0 & 36 \\
Z & 6 & 6 & 0 & 6 & 0 & 0 & 3 & 6 & 6.0 & 6 \\
ANI & 8 & 0 & 0 & 1 & 0 & 0 & 0 & 8 & 8.0 & 8 \\
\midrule
Total & 181 & 113 & 20 & 97 & 27 & 64 & 67 & 173 & 172.3 & 172 \\
\bottomrule
\end{tabular}
\end{table}

\subsection{The pricing algorithm against DP1 and DP2}\label{sec:dpcmp}

To isolate the pricing algorithm, we recorded the pricing problems met during the root column generation of two
instances per family, size and coloring, without MH, so that column generation runs longer and meets more varied dual
values, and with a limit of 300 seconds. We kept at most 20 problems per instance, or five when the capacity is $10^6$, evenly spaced and including the last
one. Sixteen instances, among them all those of the family Z, are solved before any pricing problem arises. In a separate
experiment, run on another laptop (Intel Core i7-1165G7, 32~GB of memory), we compared our algorithm on
these problems with the published code of DP1 and DP2 \citep{ciccarelli2026}, which we only extended to signed 64-bit
profits, counters and a time limit of 60 seconds per problem. All algorithms ran on the same machine, and we report
speed-ups only. As the sizes and the capacity do not change during column generation, every algorithm allocates the memory
of its tables once, before the clock starts; filling the tables is timed. No algorithm receives an initial solution. We
leave out the problems solved at once because the optimal knapsack satisfies the color condition. The algorithms return
the same optimal value on every problem that they solve.

For each family, Table~\ref{tab:dpcmp} gives the number of problems (\emph{Probl.}) and, against DP1 and DP2, the geometric
mean of the speed-ups of our algorithm (\emph{Mean}), the ratio of the total times (\emph{Total}) and the percentage of
problems on which our algorithm is faster (\emph{Faster}). On our pricing problems with a capacity below $10^6$, our
algorithm is 2.7 times faster than DP1 and 5.2 times faster than DP2 in geometric mean, and it is faster than each of them
on 98\% of the problems. The speed-ups compare two programs and thus reflect both the algorithms and their implementation.
The number of labels depends on the algorithm only: with the rules and the item order of DP1, our own program creates 3.4
times as many labels in total on these problems; dominance after every type and our item order reduce this factor to 2.2,
and item types to 1.

With a capacity of $10^6$, the tables of DP1 and DP2, which have one entry per item and unit of capacity, take about
4~GB for 102 items, 20~GB for 501 and 80~GB for 2001. We therefore ran both only on the instances with 102 items, where our
algorithm is more than 200 times faster in geometric mean. It uses no knapsack table there but the cheaper bounds of
Section~\ref{sec:pricing}, which prune fewer labels, so the dominance rules have to limit their number. Our algorithm
solves the 315 problems recorded with this capacity, with up to 10\,002 items. With the rules and the item order of DP1 instead, which compares
labels of different loads only at the end of a color, it exceeds $10^7$ labels in one stage on 114 of them. We return to these instances
in Section~\ref{sec:lp}.

For completeness, the last three rows give the results on the benchmark of \citet{ciccarelli2026}, for which our
algorithm was not designed. It is faster than DP1 and DP2 on the synthetic and uniform instances. On the Zipf instances,
where one color dominates, it is faster than DP1 and comparable to DP2 in geometric mean, but both need less time in total.

\begin{table}[htbp]
\centering\footnotesize
\caption{Speed-ups of our algorithm over the published code of DP1 and DP2.}
\label{tab:dpcmp}
\begin{tabular}{lrrrrrrr}
\toprule
& & \multicolumn{3}{c}{Over DP1} & \multicolumn{3}{c}{Over DP2} \\
\cmidrule(lr){3-5}\cmidrule(lr){6-8}
Set & Probl. & Mean & Total & Faster & Mean & Total & Faster \\
\midrule
AI & 209 & 1.9 & 2.3 & 96 & 28.6 & 54.6 & 100 \\
ANI & 80 & 2.3 & 2.8 & 100 & 17.7 & 27.2 & 100 \\
U & 51 & 1.6 & 1.6 & 100 & 3.8 & 4.0 & 100 \\
FalkenauerT & 312 & 2.0 & 2.2 & 97 & 2.2 & 2.1 & 96 \\
Random10--80 $10^3$ & 173 & 2.6 & 4.1 & 98 & 3.4 & 4.5 & 100 \\
Random25--50 $10^3$ & 352 & 4.6 & 13.2 & 100 & 4.0 & 7.7 & 98 \\
All of the above & 1\,177 & 2.7 & 3.5 & 98 & 5.2 & 41.6 & 98 \\
\midrule
Random, 102 items, $10^6$ & 26 & 212 & 79.7 & 100 & 275 & 106 & 100 \\
\midrule
Synthetic & 1\,286 & 1.8 & 1.2 & 94 & 2.6 & 13.9$^*$ & 84 \\
Uniform & 127\,910 & 1.6 & 1.4 & 92 & 3.6 & 3.9 & 99 \\
Zipf & 63\,397 & 1.4 & 0.8 & 56 & 1.0 & 0.9 & 38 \\
\bottomrule
\end{tabular}

\smallskip
$^*$ DP2 reached the time limit on 13 problems, so the actual value is higher.
\end{table}

\subsection{The open instances}\label{sec:open}

None of the three runs of 300 seconds solves 190 instances, and we gave each of them one hour. They fall into
two groups. On 122 of them, the root linear program is solved in about five minutes: within 300 seconds in the first
run for 120, and for the other two only in their run of one hour, after 233 and 322 seconds. The remaining 68, 66 random instances with a capacity of $10^6$ and
two with 10\,002 items and a capacity of 1001, have a root linear program that is not solved within 300 seconds.

The extra time pays off only in the first group, where 16 instances are closed. On 15 of them, a better solution is
found: 11 times by the rounding at a tree node, twice by the relax-and-fix and twice by MH. On the last one, a
Random10--80 instance with two colors and 2001 items, the root linear program is solved after 322 seconds and its
bound proves the incumbent optimal. In the second group, no instance is closed, no lower bound rises and no solution beats the best of the
three runs of 300 seconds. In neither group
does the tree raise a lower bound. An hour, twelve times the original limit, therefore closes 16 of the 190 instances,
all of them through a better solution or a late root bound; of the 174 that stay open, 155 have a gap of one bin. The two groups stay open for different reasons, which we
examine in turn.

\paragraph{Root solved: labels explode in the tree}\label{sec:explosion} In the first group, the tree runs for
most of the hour and never raises a lower bound, and on the AI instances with many colors, much of that hour goes into
the labeling algorithm. Table~\ref{tab:explosion} measures the size of the labeling algorithm on the AI instances with 402 and 600 items, by
number of colors (\emph{Col.}) and size. The size of a run is the largest stage of the labeling algorithm, that is,
the largest number of labels kept after dominance in one stage, over all the pricing calls of the run. The table gives
the number of runs and the median of this size in three groups: the instances closed at the root in the first run of 300 seconds
(\emph{Root}), those on which the first run explores more than one node (\emph{Tree, 300 s}, with also the maximum), and
the runs of one hour on the open instances (\emph{1 h}). For the latter, it also gives the maximum, the median depth
reached in the tree, the share of the time, in percent, spent in the labeling algorithm (\emph{DP}) and in the linear
programs (\emph{LP}), and the number of runs in which nodes were lost because of the label limits (\emph{lost}).

At the root, the labeling algorithm is cheap. On the AI instances closed at the root, its largest stage holds a
hundred labels or fewer on the median instance, and many problems are solved by the
fathoming rule without any stage at all. The tree changes this. The dual values of the branched arcs weaken the
dominance tests, which need a margin, and switch off the fathoming rule upstream of the branched arcs. With twenty colors
the effect is dramatic: on AI-Q20 with 402 items the largest stage reaches 0.7 million labels on the median run within 300 seconds and
2.7 million within an hour, and the labeling algorithm then takes more than half of the running time. On six
AI-Q20 instances, one with 402 items and five with 600, some nodes exceeded the label limits and were lost; since their bound was the root bound, the
reported lower bound did not change. With two colors, the stages stay small and the linear program again dominates the
running time. The instances with one color per item (QN) behave differently for a simple reason: each block holds
one item, so the deficit is always zero, the color condition is void, and the stronger dominance of
Proposition~\ref{prop:dominance} applies after every type; the labels reduce to those of a knapsack problem. We attribute the growth from 5 to 20 colors to the blocks: with 2 or
5 colors the color condition binds early, while with 20 colors of 20 to 30 types each, many labels with different
$(t,b,e)$ coexist within a block, where only labels with equal $(t,b,e)$ merge.

\begin{table}[htbp]
\centering\footnotesize
\caption{Largest stage of the labeling algorithm on the AI instances with 402 and 600 items.}
\label{tab:explosion}
\setlength{\tabcolsep}{3.5pt}
\begin{tabular}{llrrrrrrrrrrrr}
\toprule
& & \multicolumn{2}{c}{Root} & \multicolumn{3}{c}{Tree, 300 s} & \multicolumn{7}{c}{1 h, open instances} \\
\cmidrule(lr){3-4}\cmidrule(lr){5-7}\cmidrule(lr){8-14}
Col. & Size & runs & med. & runs & med. & max & runs & med. & max & depth & DP & LP & lost \\
\midrule
HalfQ2 & 402 & 8 & 100 & 14 & 5\,078 & 25\,899 & 3 & 5\,401 & 27\,678 & 38 & 32 & 46 & 0 \\
HalfQ2 & 600 & 17 & 100 & 26 & 8\,050 & 175\,869 & 17 & 16\,323 & 49\,735 & 56 & 22 & 57 & 0 \\
Q2 & 402 & 15 & 100 & 10 & 4\,422 & 19\,932 & 5 & 9\,971 & 16\,437 & 46 & 10 & 68 & 0 \\
Q2 & 600 & 22 & 100 & 23 & 10\,797 & 31\,926 & 21 & 29\,447 & 68\,374 & 49 & 16 & 66 & 0 \\
Q5 & 402 & 15 & 6 & 7 & 83\,460 & 112\,953 & 5 & 88\,582 & 119\,763 & 68 & 25 & 58 & 0 \\
Q5 & 600 & 27 & 11 & 22 & 101\,306 & 247\,990 & 17 & 202\,556 & 281\,614 & 55 & 40 & 46 & 0 \\
Q20 & 402 & 15 & 0 & 10 & 702\,599 & 2\,542\,448 & 4 & 2\,742\,756 & 3\,869\,841 & 58 & 61 & 28 & 1 \\
Q20 & 600 & 27 & 1 & 22 & 1\,376\,283 & 3\,520\,857 & 16 & 2\,232\,909 & 5\,862\,863 & 62 & 68 & 23 & 5 \\
QN & 402 & 17 & 0 & 9 & 18 & 85\,745 & 2 & 90\,590 & 93\,849 & 55 & 24 & 58 & 0 \\
QN & 600 & 22 & 0 & 26 & 29\,046 & 266\,258 & 11 & 201\,033 & 227\,354 & 54 & 52 & 38 & 0 \\
\bottomrule
\end{tabular}
\end{table}

\paragraph{Root not solved: degeneracy of the master}\label{sec:lp} The second group is stopped earlier, at
the root. On 70 instances, 67 random instances with a capacity of $10^6$ and at least 2001 items and three with 10\,002 items
and a capacity of 1001, the root linear program is not solved within 300 seconds. Table~\ref{tab:noroot} shows where the time goes in the
first run, by family and size. For each group, it gives the number of instances, the average number of item types
(\emph{Types}), the average number of pricing calls (\emph{Calls}) and of simplex iterations in thousands
(\emph{Iter.}), the share of the time after MH, in percent, spent in the linear programs (\emph{LP}) and in the pricing
problem (\emph{Pricing}), and the average gap between the upper and the lower bound, in bins (\emph{Gap}). On the
Random25--50 instances with a capacity of $10^6$, the simplex method takes 82\% to 95\% of the time after MH, and the
pricing problem 2\% to 16\%: on average,
0.5 to 1.0 million simplex iterations are spent on about 400 pricing calls. The master is highly degenerate. These instances
have total sizes that fill $\LB_0$ bins exactly, so the linear program must find a combination of exactly full bins,
and each new column moves the solution by a tiny amount. The situation is different on the Random10--80 instances with
2001 items, where the pricing problem takes most of the time: the capacity is too large for the knapsack table, and the
cheaper completion bounds are much weaker when items are large.

\begin{table}[htbp]
\centering\footnotesize
\caption{Instances whose root linear program is not solved within 300 seconds.}
\label{tab:noroot}
\begin{tabular}{llrrrrrrr}
\toprule
Family & Size & Inst. & Types & Calls & Iter. & LP & Pricing & Gap \\
\midrule
Random10--80 & 2001/$10^6$ & 2 & 1998 & 224 & 185 & 11 & 88 & 1.0 \\
Random10--80 & 10002/$10^6$ & 15 & 9984 & 313 & 270 & 72 & 27 & 1.9 \\
Random10--80 & 10002/$10^3$ & 1 & 7239 & 165 & 810 & 95 & 3 & 1.0 \\
Random25--50 & 2001/$10^6$ & 25 & 1998 & 464 & 966 & 82 & 16 & 1.0 \\
Random25--50 & 10002/$10^6$ & 25 & 9921 & 340 & 485 & 95 & 2 & 1.5 \\
Random25--50 & 10002/$10^3$ & 2 & 10002 & 30 & 83 & 99 & 1 & 2.0 \\
\bottomrule
\end{tabular}
\end{table}

For the Random25--50 instances, the optimal value is known to be $\LB_0=n/3$, so their gap in
Table~\ref{tab:noroot}, one bin with 2001 items and one to three with 10\,002, is entirely on
the primal side, and solving the root linear program would not prove anything new.
What it would bring is a fractional solution to round.

Two of the 70 instances belong to the first group above, and one of them was closed. The other 68 form the second group, and
the hour did little for them. Only three root linear programs were solved: two on Random25--50 instances with
10\,002 items and a capacity of 1001, just before 300 seconds, and one on Random10--80 Q5 with 2001 items, after 23
minutes, where the tree then explored 318 nodes without closing the gap of one bin.

The hour does show where the time goes once column generation has run longer, and the answer depends on the size.
With 10\,002 items and a capacity of $10^6$, the linear programs keep 46\% to 88\% of the time after MH on
Random10--80 and 97\% to 100\% on Random25--50, where the master grows to between 84 and 551 thousand columns. With 2001
items, it is the other way round: the pricing problem takes 79\% to 96\% of the time on Random25--50, although it took
only 16\% of the first 300 seconds. The pricing problems thus become harder as the dual values approach their
optimum. On four Random10--80 instances with 10\,002 items, two with five colors and two
with 20, a pricing call exceeded the label limits after 16 to 50 minutes and the run stopped; their lower bound stays
at $\LB_0$.
Stabilization of the duals \citep{dumerle1999} and dual-optimal
inequalities \citep{benamor2006} are the natural remedies for the degeneracy of the master; in a few tests, smoothing of
the dual values did not help, and the barrier method made progress but needed several seconds per solve. We leave this
question open.

\section{Conclusion}\label{sec:conclusion}

We have presented a branch-and-price algorithm for the colored bin packing problem built around a labeling algorithm
for the colored knapsack problem with multiplicities. A single integer, the deficit, carries the color condition of a partial bin; it allows a stronger dominance rule and supports a branching scheme on transition arcs that
adds no state to the pricing problem. The labeling algorithm is 2.7 and 5.2 times faster in geometric mean than the
dynamic programs DP1 and DP2 of Ciccarelli, Helber and M\"uhmer on the pricing problems of our column generation with a capacity below $10^6$. Item types and dominance tests after every type reduce the number of labels, and the algorithm remains usable with a capacity of $10^6$, where their tables become too large. With safe bounds, the
algorithm proves the optimality of 1773 of the 1947 instances of the literature, 330 of them for the first time. Most
of these new results do not come from better bounds, which are often trivial on this problem, but from the
combination of the two sides: MH gives a good start, the linear relaxation guides the search for a better packing, and
the safe bound proves that the packing is optimal.

The instances that remain open fall into two groups. On the largest random instances, the master linear program, not
the pricing problem, limits the method; a column generation that copes better with degeneracy is needed there. On the
other open instances, almost always with a gap of one bin and, whenever their root linear program is solved, a root bound equal to the trivial bound, the question is
primal: does a solution with $\LB_0$ bins exist? Better heuristics, or a way for the tree to prove that none exists, are the two directions we see.

\section*{Acknowledgements}
This research was supported by the Secretariat of Science, Humanities, Technology, and Innovation of Mexico through grant CBF-2025-I-2005.

\section*{Data availability statement}
The benchmark instances and the raw experimental results are available at
\url{https://github.com/VincentALBoyer/OR-Repository} in the folder \texttt{ColoredBinPacking}.

\bibliographystyle{plainnat}
\bibliography{refs}

@article{borges2024,
  author  = {Borges, Yulle G. F. and Schouery, Rafael C. S. and Miyazawa, Fl{\'a}vio K.},
  title   = {Mathematical models and exact algorithms for the {C}olored {B}in {P}acking {P}roblem},
  journal = {Computers \& Operations Research},
  volume  = {164},
  pages   = {106527},
  year    = {2024},
  doi     = {10.1016/j.cor.2023.106527}
}

@article{sadykov2019,
  author  = {Sadykov, Ruslan and Vanderbeck, Fran{\c{c}}ois and Pessoa, Artur and Tahiri, Issam and Uchoa, Eduardo},
  title   = {Primal heuristics for branch and price: the assets of diving methods},
  journal = {INFORMS Journal on Computing},
  volume  = {31},
  number  = {2},
  pages   = {251--267},
  year    = {2019},
  doi     = {10.1287/ijoc.2018.0822}
}

@article{dasilva2024,
  author  = {da Silva, Renan F. F. and Borges, Yulle G. F. and Schouery, Rafael C. S.},
  title   = {Fast neighborhood search heuristics for the colored bin packing problem},
  journal = {Annals of Operations Research},
  volume  = {343},
  number  = {1},
  pages   = {125--152},
  year    = {2024},
  doi     = {10.1007/s10479-024-06323-8}
}

@article{ciccarelli2026,
  author  = {Ciccarelli, Fabio and Helber, Alexander and M{\"u}hmer, Erik},
  title   = {The colored knapsack problem: structural properties and exact algorithms},
  journal = {International Transactions in Operational Research},
  year    = {2026},
  note    = {Published online},
  doi     = {10.1111/itor.70302}
}

@misc{ciccarelli2026approx,
  author = {Ciccarelli, Fabio and Furini, Fabio},
  title  = {A tight 1/3-approximation algorithm and fully polynomial-time approximation schemes for the colored knapsack problem},
  year   = {2026},
  howpublished = {arXiv:2609.17713},
  doi    = {10.48550/arXiv.2609.17713}
}

@inproceedings{kondakov2018,
  author    = {Kondakov, Artem and Kochetov, Yury},
  title     = {A core heuristic and the branch-and-price method for a bin packing problem with a color constraint},
  booktitle = {Optimization Problems and Their Applications (OPTA 2018)},
  editor    = {Eremeev, Anton and Khachay, Michael and Kochetov, Yury and Pardalos, Panos},
  series    = {Communications in Computer and Information Science},
  publisher = {Springer},
  address   = {Cham},
  pages     = {309--320},
  year      = {2018},
  doi       = {10.1007/978-3-319-93800-4_25}
}

@article{barkel2025,
  author  = {Barkel, Mathijs and Delorme, Maxence and Malaguti, Enrico and Monaci, Michele},
  title   = {Bounds and heuristic algorithms for the bin packing problem with minimum color fragmentation},
  journal = {European Journal of Operational Research},
  volume  = {320},
  number  = {1},
  pages   = {57--68},
  year    = {2025},
  doi     = {10.1016/j.ejor.2024.08.007}
}

@inproceedings{balogh2013,
  author    = {Balogh, J{\'a}nos and B{\'e}k{\'e}si, J{\'o}zsef and D{\'o}sa, Gy{\"o}rgy and Kellerer, Hans and Tuza, Zsolt},
  title     = {Black and white bin packing},
  booktitle = {Approximation and Online Algorithms (WAOA 2012)},
  series    = {Lecture Notes in Computer Science},
  volume    = {7846},
  pages     = {131--144},
  publisher = {Springer},
  year      = {2013},
  doi       = {10.1007/978-3-642-38016-7_12}
}

@article{balogh2015online,
  author  = {Balogh, J{\'a}nos and B{\'e}k{\'e}si, J{\'o}zsef and D{\'o}sa, Gy{\"o}rgy and Epstein, Leah and Kellerer, Hans and Tuza, Zsolt},
  title   = {Online results for black and white bin packing},
  journal = {Theory of Computing Systems},
  volume  = {56},
  number  = {1},
  pages   = {137--155},
  year    = {2015},
  doi     = {10.1007/s00224-014-9538-8}
}

@article{balogh2015offline,
  author  = {Balogh, J{\'a}nos and B{\'e}k{\'e}si, J{\'o}zsef and D{\'o}sa, Gy{\"o}rgy and Epstein, Leah and Kellerer, Hans and Levin, Asaf and Tuza, Zsolt},
  title   = {Offline black and white bin packing},
  journal = {Theoretical Computer Science},
  volume  = {596},
  pages   = {92--101},
  year    = {2015},
  doi     = {10.1016/j.tcs.2015.06.045}
}

@inproceedings{dosa2014,
  author    = {D{\'o}sa, Gy{\"o}rgy and Epstein, Leah},
  title     = {Colorful bin packing},
  booktitle = {Algorithm Theory -- SWAT 2014},
  series    = {Lecture Notes in Computer Science},
  volume    = {8503},
  pages     = {170--181},
  publisher = {Springer},
  year      = {2014},
  doi       = {10.1007/978-3-319-08404-6_15}
}

@article{bohm2018,
  author  = {B{\"o}hm, Martin and D{\'o}sa, Gy{\"o}rgy and Epstein, Leah and Sgall, Ji{\v{r}}{\'i} and Vesel{\'y}, Pavel},
  title   = {Colored bin packing: Online algorithms and lower bounds},
  journal = {Algorithmica},
  volume  = {80},
  number  = {1},
  pages   = {155--184},
  year    = {2018},
  doi     = {10.1007/s00453-016-0248-2}
}

@article{pessoa2020,
  author  = {Pessoa, Artur and Sadykov, Ruslan and Uchoa, Eduardo and Vanderbeck, Fran{\c{c}}ois},
  title   = {A generic exact solver for vehicle routing and related problems},
  journal = {Mathematical Programming},
  volume  = {183},
  number  = {1--2},
  pages   = {483--523},
  year    = {2020},
  doi     = {10.1007/s10107-020-01523-z}
}

@article{gilmore1961,
  author  = {Gilmore, Paul C. and Gomory, Ralph E.},
  title   = {A linear programming approach to the cutting-stock problem},
  journal = {Operations Research},
  volume  = {9},
  number  = {6},
  pages   = {849--859},
  year    = {1961},
  doi     = {10.1287/opre.9.6.849}
}

@article{valerio1999,
  author  = {Val{\'e}rio de Carvalho, J. M.},
  title   = {Exact solution of bin-packing problems using column generation and branch-and-bound},
  journal = {Annals of Operations Research},
  volume  = {86},
  pages   = {629--659},
  year    = {1999},
  doi     = {10.1023/A:1018952112615}
}

@article{lubbecke2005,
  author  = {L{\"u}bbecke, Marco E. and Desrosiers, Jacques},
  title   = {Selected topics in column generation},
  journal = {Operations Research},
  volume  = {53},
  number  = {6},
  pages   = {1007--1023},
  year    = {2005},
  doi     = {10.1287/opre.1050.0234}
}

@article{farley1990,
  author  = {Farley, A. A.},
  title   = {A note on bounding a class of linear programming problems, including cutting stock problems},
  journal = {Operations Research},
  volume  = {38},
  number  = {5},
  pages   = {922--923},
  year    = {1990},
  doi     = {10.1287/opre.38.5.922}
}

@incollection{ryan1981,
  author    = {Ryan, David M. and Foster, Brian A.},
  title     = {An integer programming approach to scheduling},
  booktitle = {Computer Scheduling of Public Transport: Urban Passenger Vehicle and Crew Scheduling},
  editor    = {Wren, Anthony},
  publisher = {North-Holland},
  address   = {Amsterdam},
  pages     = {269--280},
  year      = {1981}
}

@article{delorme2016,
  author  = {Delorme, Maxence and Iori, Manuel and Martello, Silvano},
  title   = {Bin packing and cutting stock problems: Mathematical models and exact algorithms},
  journal = {European Journal of Operational Research},
  volume  = {255},
  number  = {1},
  pages   = {1--20},
  year    = {2016},
  doi     = {10.1016/j.ejor.2016.04.030}
}

@article{delorme2018,
  author  = {Delorme, Maxence and Iori, Manuel and Martello, Silvano},
  title   = {{BPPLIB}: a library for bin packing and cutting stock problems},
  journal = {Optimization Letters},
  volume  = {12},
  number  = {2},
  pages   = {235--250},
  year    = {2018},
  doi     = {10.1007/s11590-017-1192-z}
}

@article{wei2020,
  author  = {Wei, Lijun and Luo, Zhixing and Baldacci, Roberto and Lim, Andrew},
  title   = {A new branch-and-price-and-cut algorithm for one-dimensional bin-packing problems},
  journal = {INFORMS Journal on Computing},
  volume  = {32},
  number  = {2},
  pages   = {428--443},
  year    = {2020},
  doi     = {10.1287/ijoc.2018.0867}
}

@article{baldacci2024,
  author  = {Baldacci, Roberto and Coniglio, Stefano and Cordeau, Jean-Fran{\c{c}}ois and Furini, Fabio},
  title   = {A numerically exact algorithm for the bin-packing problem},
  journal = {INFORMS Journal on Computing},
  volume  = {36},
  number  = {1},
  pages   = {141--162},
  year    = {2024},
  doi     = {10.1287/ijoc.2022.0257}
}

@book{martello1990,
  author    = {Martello, Silvano and Toth, Paolo},
  title     = {Knapsack Problems: Algorithms and Computer Implementations},
  publisher = {John Wiley \& Sons},
  address   = {Chichester},
  year      = {1990},
   url     = {https://silvano333.github.io/kp.html}
}

@article{mladenovic1997,
  author  = {Mladenovi{\'c}, Nenad and Hansen, Pierre},
  title   = {Variable neighborhood search},
  journal = {Computers \& Operations Research},
  volume  = {24},
  number  = {11},
  pages   = {1097--1100},
  year    = {1997},
  doi     = {10.1016/S0305-0548(97)00031-2}
}

@article{benamor2006,
  author  = {Ben Amor, Hatem and Desrosiers, Jacques and Val{\'e}rio de Carvalho, Jos{\'e} Manuel},
  title   = {Dual-optimal inequalities for stabilized column generation},
  journal = {Operations Research},
  volume  = {54},
  number  = {3},
  pages   = {454--463},
  year    = {2006},
  doi     = {10.1287/opre.1060.0278}
}

@article{dumerle1999,
  author  = {du Merle, Olivier and Villeneuve, Daniel and Desrosiers, Jacques and Hansen, Pierre},
  title   = {Stabilized column generation},
  journal = {Discrete Mathematics},
  volume  = {194},
  number  = {1--3},
  pages   = {229--237},
  year    = {1999},
  doi     = {10.1016/S0012-365X(98)00213-1}
}

@misc{gurobi13,
  author = {{Gurobi Optimization, LLC}},
  title  = {Gurobi Optimizer Reference Manual, version 13.0},
  year   = {2026},
  howpublished = {\url{https://www.gurobi.com}}
}

\end{document}